\documentclass[preprint,11pt]{elsarticle}

\usepackage[T1]{fontenc}
\usepackage[utf8]{inputenc}
\usepackage{lmodern}
\usepackage{amsmath,amssymb,amsthm}
\usepackage{xcolor,microtype}
\colorlet{revision}{red}

\usepackage[colorlinks=true]{hyperref}
\AtBeginDocument{\hypersetup{citecolor=blue,linkcolor=.,urlcolor=.,filecolor=.}}
\hypersetup{pdftitle={The singular braid group is linear},pdfauthor={Hatice Cay and Mohamad N. Nasser}}
\newcommand{\QQ}{\mathbb{Q}}
\newcommand{\ZZ}{\mathbb{Z}}

\biboptions{sort&compress}
\newtheoremstyle{journal}{8pt}{8pt}{\itshape}{0pt}{\bfseries}{}{0.6em}{}
\theoremstyle{journal}
\newtheorem{theorem}{Theorem}

\newtheorem{corollary}[theorem]{Corollary}
\newtheorem{lemma}{Lemma}
\newtheorem{result}[lemma]{Theorem}
\newtheorem{consequence}[lemma]{Corollary}
\newtheorem{proposition}[lemma]{Proposition}
\newtheorem{koberda}[lemma]{Theorem}
\newtheoremstyle{journaldef}{8pt}{8pt}{\normalfont}{0pt}{\bfseries}{}{0.6em}{}
\theoremstyle{journaldef}
\newtheorem{definition}[lemma]{Definition}
\newtheorem{remark}[lemma]{Remark}

\newcommand{\SB}{SB_n}
\newcommand{\SM}{SM_n}

\begin{document}

\begin{frontmatter}

\title{The singular braid group is linear}

\author[1]{Hatice \c{C}ay}
\ead{hcay@medipol.edu.tr}

\author[2]{Mohamad N. Nasser\corref{cor1}}
\ead{m.nasser@bau.edu.lb}
\cortext[cor1]{Corresponding author}

\affiliation[1]{organization={IMU Vocational School, Istanbul Medipol University},
            city={Istanbul},
            postcode={34810},
            country={Turkey}}
\affiliation[2]{organization={Department of Mathematics and Computer Science, Beirut Arab University},
            addressline={P.O. Box 11-5020},
            city={Beirut},
            country={Lebanon}}

\begin{abstract}
For a representation $\rho$ of the braid group $B_n$, we study the $\Phi$-type extension of $\rho$ to the singular braid group $\SB$, given by $\tau_i\longmapsto a\rho(\sigma_i)+b\rho(\sigma_i)^{-1}+cI$ for $1\le i\le n-1$. First, for an indeterminate $a$, we show that the $\Phi$-type extension of the Burau representation to $SB_n$ with parameters $(1-a,0,a)$ is faithful if and only if the Burau representation of $B_n$ itself is faithful, that is, if and only if $n\le 4$. Second, we prove that the $\Phi$-type extension of the Lawrence--Krammer--Bigelow (LKB) representation of $B_n$ to $\SB$ is faithful for all $n\ge 2$ when $a$, $b$ and $c$ are indeterminates. Hence $\SB$ is linear for all $n\ge 2$.
\end{abstract}


\end{frontmatter}

\section{Introduction}
Let $n\ge 2$ be an integer. The singular braid monoid $\SM$ on $n$ strands was introduced independently by Baez \cite{Baez} and Birman \cite{Birman}. The idea is to allow the strands of a braid to intersect in finitely many double points, in order to study Vassiliev invariants. The monoid $\SM$ extends the braid group $B_n$ on $n$ strands, introduced by Artin \cite{Artin}, by singular generators $\tau_1,\tau_2,\dots,\tau_{n-1}$. The singular braid group $\SB$ was introduced by Fenn, Keyman and Rourke \cite{FKR}. The idea is to make the generators $\tau_i$ invertible, and they proved that $\SM$ embeds in $\SB$.

Recall that a group or a monoid is called linear if it admits a faithful representation by matrices of finite size over a field. The Burau representation \cite{Burau} of $B_n$ is faithful for $n\le 3$ \cite{MagnusPeluso} and, by a recent preprint \cite{BBB}, for $n=4$. It is unfaithful for $n\ge 9$ by Moody \cite{Moody}, for $n\ge 6$ by Long and Paton \cite{LongPaton}, and for $n=5$ by Bigelow \cite{Bigelow99}. On the other hand, the Lawrence--Krammer--Bigelow (LKB) representation, introduced by Lawrence \cite{Lawrence}, is faithful for all $n\ge 2$ \cite{Bigelow01,Krammer02}, and so $B_n$ is linear. For singular braids, Gemein \cite[Proposition 2.3]{Gemein} found the universal local extension of the Burau representation to $\SM$; local extensions are defined in Section \ref{sec:bur}. With $y=1-a$ it is the $\Phi$-type extension with parameters $(1-a,0,a)$ considered below. For $n=3$, Dasbach and Gemein \cite[Theorem 3.3]{DasbachGemein} proved that its reduced form is faithful on $SM_3$, and their argument is carried out on the group $SB_3$. Thus the linearity of $SB_3$ is due to them. The linearity of $\SB$ for general $n$ is raised as a question in \cite{BCK}.

Bardakov, Chbili and Kozlovskaya \cite[Theorem 3.2 of the preprint version arXiv:2403.00516v1]{BCK} gave the extension $\tau_i\longmapsto u\rho_{LKB}(\sigma_i)+vI$, $1\le i\le n-1$, of the LKB representation $\rho_{LKB}$ to $\SM$, and to $\SB$ when the images of the $\tau_i$ are invertible. It is the case $b=0$ of the three-parameter family $\tau_i\longmapsto a\rho_{LKB}(\sigma_i)+b\rho_{LKB}(\sigma_i)^{-1}+cI$, $1\le i\le n-1$, considered below. Faithfulness requires a separate argument. Paris \cite{Paris} proved injectivity of the desingularization map from $\SM$ to $\ZZ[B_n]$. However, a faithful representation of $B_n$ need not be injective on $\ZZ[B_n]$, so this does not by itself give the faithfulness of the extensions above.

Let $\rho\colon B_n\longrightarrow \mathrm{GL}_m(\mathbb{K})$ be a representation over a field $\mathbb{K}$, and let $a,b,c \in \mathbb{K}$. In \cite{BCK}, Bardakov, Chbili and Kozlovskaya extended $\rho$ to a representation $\Phi\colon\SM\longrightarrow \mathrm{M}_m(\mathbb{K})$ of the singular braid monoid, given by
\begin{equation}\label{eq:phi}
\sigma_i\longmapsto\rho(\sigma_i)\ \text{and}\ \tau_i\longmapsto a\rho(\sigma_i)+b\rho(\sigma_i)^{-1}+cI\ \text{for } 1\le i\le n-1.
\end{equation}
We call $\Phi$ the $\Phi$-type extension of $\rho$ to $\SM$ with parameters $(a,b,c)$. If the matrices $\Phi(\tau_i)$ are invertible, then $\Phi$ extends to a representation of $\SB$, which we call the $\Phi$-type extension of $\rho$ to $\SB$. The faithfulness of $\Phi$-type extensions to $\SM$ was studied in \cite{NasserBAG} for some cases. In this paper we study the faithfulness of these extensions for the Burau and the LKB representations. Our main results are as follows.

\begin{theorem}\label{thm:burau}
Let $t$ and $a$ be indeterminates over $\mathbb{Z}$. The $\Phi$-type extension of the Burau representation to $\SB$ with parameters $(1-a,0,a)$ is faithful if and only if the Burau representation of $B_n$ is faithful, that is, if and only if $n\le 4$.
\end{theorem}
\begin{theorem}\label{thm:lkb}
Let $n\ge 2$ and let $q$, $t$, $a$, $b$ and $c$ be indeterminates over $\mathbb{Z}$. The $\Phi$-type extension of the LKB representation to $\SB$ with parameters $(a,b,c)$ is faithful.
\end{theorem}
\begin{corollary}\label{cor:linear}
The singular braid group $\SB$ is linear for all $n\ge 2$. Consequently, the singular braid monoid $\SM$, which embeds in $\SB$ \cite{FKR}, is also linear for all $n\ge 2$.
\end{corollary}

The paper is organized as follows. Section \ref{sec:pre} recalls the main objects and tools. Section \ref{sec:str} describes the structure of $\SB$. In Section \ref{sec:bur} we prove Theorem \ref{thm:burau}, and in Section \ref{sec:lkb} we prove Theorem \ref{thm:lkb} and Corollary \ref{cor:linear}.

\section{Background and Main Tools}\label{sec:pre}
We begin with the definitions of the main algebraic structures in our work.

\begin{definition}\label{def:sb}
Let $n\ge 2$. The braid group $B_n$, introduced by Artin \cite{Artin}, is the group generated by $\sigma_1,\sigma_2,\dots,\sigma_{n-1}$ subject to the relations
\begin{align}
\sigma_i\sigma_{i+1}\sigma_i&=\sigma_{i+1}\sigma_i\sigma_{i+1} & &\text{for } 1\le i\le n-2,\label{eq:b1}\\
\sigma_i\sigma_j&=\sigma_j\sigma_i & &\text{for } 1\le i,j\le n-1,\ |i-j|\ge 2.\label{eq:b2}
\end{align}
\end{definition}

\begin{definition}\label{def:sm}
Let $n\ge 2$. The singular braid monoid $\SM$, introduced independently by Baez \cite{Baez} and Birman \cite{Birman}, is the monoid generated by $\sigma_1^{\pm1},\sigma_2^{\pm1},\dots,\sigma_{n-1}^{\pm1}$ and $\tau_1,\tau_2,\dots,\tau_{n-1}$ subject to the relations of $B_n$, the relations $\sigma_i\sigma_i^{-1}=\sigma_i^{-1}\sigma_i=1$ for $1\le i\le n-1$ and
\begin{align}
\tau_i\tau_j&=\tau_j\tau_i & &\text{for } 1\le i,j\le n-1,\ |i-j|\ge 2,\label{eq:s1}\\
\sigma_i\tau_j&=\tau_j\sigma_i & &\text{for } 1\le i,j\le n-1,\ |i-j|\ne 1,\label{eq:s2}\\
\sigma_i\sigma_j\tau_i&=\tau_j\sigma_i\sigma_j & &\text{for } 1\le i,j\le n-1,\ |i-j|=1.\label{eq:s3}
\end{align}
The singular braid group $\SB$ \cite{FKR} is the group with the same presentation.
\end{definition}

The following proposition, stated in \cite{BCK} in a more general form, defines the $\Phi$-type extensions of representations of $B_n$ to $SM_n$ and $SB_n$.

\begin{proposition}[Bardakov, Chbili and Kozlovskaya, see {\cite[Proposition 4.1]{BCK}}]\label{prop:phi}
Let $\rho\colon B_n\longrightarrow\mathrm{GL}_m(\mathbb{K})$ be a representation of $B_n$ over a field $\mathbb{K}$, and let $a,b,c\in\mathbb{K}$. Then the map $\Phi\colon\SM\longrightarrow\mathrm{M}_m(\mathbb{K})$ given by
\[
\Phi(\sigma_i^{\pm1})=\rho(\sigma_i)^{\pm1}\ \text{and}\ \Phi(\tau_i)=a\rho(\sigma_i)+b\rho(\sigma_i)^{-1}+cI\ \text{for } 1\le i\le n-1
\]
is a representation of $\SM$ that extends $\rho$. If the matrices $\Phi(\tau_i)$ are invertible, then $\Phi$ extends to a representation of $\SB$.
\end{proposition}

We now recall the two representations of $B_n$ that we extend in this paper. Here $q$ and $t$ are indeterminates over $\mathbb{Z}$, and $I_m$ is the $m\times m$ identity matrix.

\begin{definition}\label{def:burau}
Let $n\ge 2$. The Burau representation \cite{Burau} is the representation $\rho_B\colon B_n\longrightarrow\mathrm{GL}_n(\mathbb{Z}[t^{\pm1}])$ given by
\[
\rho_B(\sigma_i)=I_{i-1}\oplus\begin{pmatrix}1-t&t\\1&0\end{pmatrix}\oplus I_{n-i-1}\ \text{for } 1\le i\le n-1.
\]
\end{definition}

For $1\le i\le n-1$, the matrix $\rho_B(\sigma_i)$ is diagonalizable over $\mathbb{Q}(t)$ with eigenvalues $1$ and $-t$, of multiplicities $n-1$ and $1$ respectively. The following theorem collects the known results on the faithfulness of $\rho_B$.

\begin{result}[\cite{MagnusPeluso,BBB,Moody,LongPaton,Bigelow99}]\label{thm:burfaith}
The Burau representation $\rho_B$ of $B_n$ is faithful if and only if $n\le 4$.
\end{result}

\begin{definition}\label{def:lkb}
Let $n\ge 2$ and let $V$ be the free module over $\mathbb{Z}[q^{\pm1},t^{\pm1}]$ of rank $n(n-1)/2$ with basis $\{v_{k,l}\}$, $1\le k<l\le n$. The LKB representation \cite{Bigelow01,Krammer02,Lawrence} is the representation $\rho_{LKB}\colon B_n\longrightarrow\mathrm{GL}(V)$ given as follows \cite{BCK} for $1\le i\le n-1$, where we write $\sigma_i(v)$ for $\rho_{LKB}(\sigma_i)(v)$:
\begin{align*}
\sigma_i(v_{i,i+1})&=tq^2v_{i,i+1}, & &\\
\sigma_i(v_{k,i})&=(1-q)v_{k,i}+qv_{k,i+1}+q(q-1)v_{i,i+1} & &\text{for } k<i,\\
\sigma_i(v_{k,i+1})&=v_{k,i} & &\text{for } k<i,\\
\sigma_i(v_{i,l})&=(1-q)v_{i,l}+qv_{i+1,l}+tq(q-1)v_{i,i+1} & &\text{for } l>i+1,\\
\sigma_i(v_{i+1,l})&=v_{i,l} & &\text{for } l>i+1,\\
\sigma_i(v_{k,l})&=v_{k,l} & &\text{for } \{k,l\}\cap\{i,i+1\}=\emptyset.
\end{align*}
\end{definition}

For $1\le i\le n-1$, the matrix $\rho_{LKB}(\sigma_i)$ is diagonalizable over $\mathbb{Q}(q,t)$ with eigenvalues $1$, $-q$ and $tq^2$, of multiplicities $(n-1)(n-2)/2$, $n-2$ and $1$ respectively. The formulas agree with those of Bigelow \cite[Theorem 4.1]{Bigelow01} after replacing $t$ by $-t$, reversing the strands and correcting a sign. Unlike the Burau representation, the LKB representation is faithful for all $n\ge 2$.

\begin{result}[\cite{Bigelow01,Krammer02}]\label{thm:lkbfaith}
The LKB representation $\rho_{LKB}$ of $B_n$ is faithful for all $n\ge 2$.
\end{result}

\begin{remark}\label{rem:phi}
Let $\Phi_B$ and $\Phi_{LKB}$ be the extensions in Theorems \ref{thm:burau} and \ref{thm:lkb}. For $1\le i\le n-1$, the matrices $\Phi_B(\tau_i)$ and $\Phi_{LKB}(\tau_i)$ have entries in $\mathbb{Z}[t^{\pm1},a]$ and $\mathbb{Z}[q^{\pm1},t^{\pm1},a,b,c]$ respectively. Their determinants are nonzero, since the matrices become $\rho_B(\sigma_i)$ for $a=0$ and $\rho_{LKB}(\sigma_i)$ for $(a,b,c)=(1,0,0)$, but these determinants are not units. Hence we take $\mathbb{K}$ to be $\mathbb{Q}(t,a)$ and $\mathbb{Q}(q,t,a,b,c)$ respectively.
\end{remark}

We now turn to the conjugates of $\sigma_1$ and their powers, which we use in Section \ref{sec:str} to describe the structure of $\SB$. Let $X$ be the conjugacy class of $\sigma_1$ in $B_n$. By \eqref{eq:b1}, conjugation by $\sigma_i\sigma_{i+1}$ maps $\sigma_i$ to $\sigma_{i+1}$ for $1\le i\le n-2$, so $\sigma_i\in X$ for all $1\le i\le n-1$. The following theorem concerns the elements that commute with $\sigma_1$.

\begin{koberda}[Fenn, Rolfsen and Zhu {\cite[Theorem 7.1]{FRZ}}]\label{thm:frz}
Let $\beta\in\SM$ and let $r$ be a nonzero integer. If $\beta$ commutes with one of the elements $\sigma_1$, $\sigma_1^r$ and $\tau_1$, then it commutes with all of them.
\end{koberda}

We now compare the elements of $X$ with their powers and describe the commuting pairs in $X$.

\begin{lemma}\label{lem:powers}
Let $n\ge 2$, let $x,y\in X$ and let $r$ be a nonzero integer.
\begin{enumerate}
\item $x^r$ and $y^r$ commute if and only if $x$ and $y$ commute.
\item If $x^r=y^r$, then $x=y$.
\item If $x$ and $y$ commute and $x\ne y$, then $n\ge4$ and there is $\eta\in B_n$ with $\eta x\eta^{-1}=\sigma_1$ and $\eta y\eta^{-1}=\sigma_3$.
\end{enumerate}
\end{lemma}
\begin{proof}
For (a), after a conjugation we may assume that $x=\sigma_1$. Let $y=\beta\sigma_1\beta^{-1}$, and suppose that $\sigma_1^r$ and $y^r$ commute. By Theorem \ref{thm:frz}, $y^r$ commutes with $\sigma_1$. So $\beta^{-1}\sigma_1\beta$ commutes with $\sigma_1^r$, and hence with $\sigma_1$, again by Theorem \ref{thm:frz}. Thus $\sigma_1$ commutes with $y$. The converse is clear.

For (b), $x$ and $y$ commute by (a), so $(xy^{-1})^r=1$. Since $B_n$ is torsion-free, we get $x=y$.

For (c), we have $n\ge3$, since $X=\{\sigma_1\}$ for $n=2$. View $B_n$ as the mapping class group of the disc with $n$ punctures. Then $\sigma_1^2$ is the Dehn twist along the boundary of the standard disc around the punctures $1,2$. So $x^2$ and $y^2$ are Dehn twists along curves $c_x$ and $c_y$, each bounding a disc with exactly two punctures; see \cite[Chapters 3 and 9]{FM}. These curves are not isotopic, since otherwise $x^2=y^2$, and so $x=y$ by (b). Since $x^2$ and $y^2$ commute, $c_x$ and $c_y$ can be made disjoint. The two discs are not nested, since otherwise $c_x$ and $c_y$ would be isotopic. So they are disjoint and $n\ge4$. Choose $\eta\in B_n$ that maps them to the standard discs around the punctures $1,2$ and $3,4$. Then $(\eta x\eta^{-1})^2=\sigma_1^2$ and $(\eta y\eta^{-1})^2=\sigma_3^2$, and the claim follows from (b).
\end{proof}

Finally, we recall a theorem of Koberda. The right-angled Artin group of a graph $\Gamma$ is the group generated by the vertices of $\Gamma$ subject to the relations $uv=vu$ whenever $u$ and $v$ are adjacent.

\begin{koberda}[Koberda \cite{Koberda}]\label{thm:koberda}
Let $n\ge 3$ and let $x_1,x_2,\dots,x_k$ be distinct elements of $X$. Then, for all sufficiently large $M$, the elements $x_1^{2M},x_2^{2M},\dots,x_k^{2M}$ are the standard generators of a right-angled Artin group, in which $x_i^{2M}$ and $x_j^{2M}$ commute if and only if $x_i$ and $x_j$ commute, for $1\le i,j\le k$.
\end{koberda}

\begin{remark}\label{rem:koberda}
Koberda's theorem \cite[Theorem 1.1]{Koberda} covers, in particular, Dehn twists on punctured surfaces; see also \cite{Seo}. If we view $B_n$ as the mapping class group of the disc with $n$ punctures, then for $1\le i\le k$ the element $x_i^2$ is the Dehn twist along a curve around two punctures, and these curves are pairwise non-isotopic by Lemma \ref{lem:powers}(b). We replace the boundary of the disc by a puncture. Since $n\ge 3$, the curves remain essential and pairwise non-isotopic, and their intersection numbers do not change. So the theorem applies to the images of $x_1^2,x_2^2,\dots,x_k^2$. The resulting injective map from the right-angled Artin group factors through $B_n$, and so the statement holds in $B_n$, by Lemma \ref{lem:powers}(a).
\end{remark}

\section{The structure of the singular braid group}\label{sec:str}
In this section we decompose $\SB$ as a semidirect product, and we use this to obtain a criterion for an element of $\SB$ to be trivial. Let $\pi\colon\SB\longrightarrow B_n$ be the homomorphism defined by $\sigma_i\longmapsto\sigma_i$ and $\tau_i\longmapsto 1$ for $1\le i\le n-1$, and let $N$ be its kernel. The restriction of $\pi$ to $B_n$ is the identity. Hence $\SB$ is the semidirect product $N\rtimes B_n$, in which $B_n$ acts on the normal subgroup $N$ by conjugation. The next proposition is the group version of a result of Paris \cite[Lemma 2.3]{Paris} on $\SM$. Godelle and Paris \cite[Propositions 2.1 and 3.1]{GP} obtained the corresponding decomposition for singular Artin monoids and described its graph by conjugates in type FC. The proposition can also be deduced from \cite[Corollary 2.2]{GP}, which embeds the singular monoid in the semidirect product of a graph group with the Artin group.

\begin{proposition}\label{prop:raag}
For every $x=\beta\sigma_1\beta^{-1}\in X$, the element $\tau_x=\beta\tau_1\beta^{-1}$ depends only on $x$. Moreover, $N$ is the right-angled Artin group with generators $\tau_x$, $x\in X$, in which $\tau_x$ and $\tau_y$ commute if and only if $x$ and $y$ commute.
\end{proposition}
\begin{proof}
Suppose that $\beta\sigma_1\beta^{-1}=\beta'\sigma_1\beta'^{-1}$. Then $\beta^{-1}\beta'$ commutes with $\sigma_1$, and by Theorem \ref{thm:frz} it also commutes with $\tau_1$. Hence $\beta\tau_1\beta^{-1}=\beta'\tau_1\beta'^{-1}$, so $\tau_x$ depends only on $x$. It follows that $\eta\tau_x\eta^{-1}=\tau_{\eta x\eta^{-1}}$ for all $\eta\in B_n$ and $x\in X$. By \eqref{eq:b1} and \eqref{eq:s3}, conjugation by $\sigma_i\sigma_{i+1}$ sends $\sigma_i$ to $\sigma_{i+1}$ and $\tau_i$ to $\tau_{i+1}$ for $1\le i\le n-2$, and so $\tau_{\sigma_i}=\tau_i$ for all $1\le i\le n-1$. Now let $x,y\in X$ be distinct elements that commute, and choose $\eta$ as in Lemma~\ref{lem:powers}(c). Then $\eta\tau_x\eta^{-1}=\tau_{\sigma_1}=\tau_1$ and $\eta\tau_y\eta^{-1}=\tau_{\sigma_3}=\tau_3$. These two elements commute by \eqref{eq:s1}, and therefore $\tau_x$ and $\tau_y$ commute.

Let $A$ be the right-angled Artin group with generators $e_x$, $x\in X$, in which $e_x$ and $e_y$ commute whenever $x$ and $y$ commute. The group $B_n$ acts on $A$ by $\eta\cdot e_x=e_{\eta x\eta^{-1}}$. By the first part of the proof, the assignments $e_x\longmapsto\tau_x$ for $x\in X$ and $\sigma_i\longmapsto\sigma_i$ for $1\le i\le n-1$ define a homomorphism $A\rtimes B_n\longrightarrow\SB$. In the other direction, $\tau_i\longmapsto e_{\sigma_i}$ and $\sigma_i\longmapsto\sigma_i$ for $1\le i\le n-1$ define a homomorphism $\SB\longrightarrow A\rtimes B_n$, because the relations of $\SB$ are preserved. Indeed, in \eqref{eq:s1} the elements $\sigma_i$ and $\sigma_j$ commute, and so do $e_{\sigma_i}$ and $e_{\sigma_j}$. In \eqref{eq:s2} conjugation by $\sigma_i$ fixes $\sigma_j$, and hence it fixes $e_{\sigma_j}$. In \eqref{eq:s3} conjugation by $\sigma_i\sigma_j$ maps $\sigma_i$ to $\sigma_j$, and hence it maps $e_{\sigma_i}$ to $e_{\sigma_j}$. The two homomorphisms are inverse to each other and compatible with the projections to $B_n$, so they identify $A$ with $N$ and $e_x$ with $\tau_x$. Since distinct generators of $A$ commute only if they are adjacent, the proof is complete.
\end{proof}

For every integer $M\ge 0$, let $\psi_M\colon\SB\longrightarrow B_n$ be the homomorphism given by $\sigma_i\longmapsto\sigma_i$ and $\tau_i\longmapsto\sigma_i^M$ for $1\le i\le n-1$. It is well defined by the relations of $B_n$. On $\SM$ these are the homomorphisms $p_n^M$ of Gemein \cite[Section 4]{Gemein}.

\begin{lemma}\label{lem:psi}
Let $n\ge 2$ and let $g\in\SB$. If $\psi_M(g)=1$ for all $M\ge 0$, then $g=1$.
\end{lemma}
\begin{proof}
Set first $n=2$. Then $SB_2$ is free abelian on $\sigma_1$ and $\tau_1$, so $g=\sigma_1^k\tau_1^l$ for some integers $k$ and $l$. Since $\sigma_1^{k+Ml}=\psi_M(g)=1$ for all $M\ge 0$, we get $k=l=0$, and so $g=1$.

Now let $n\ge 3$. Since $\psi_0=\pi$, we have $g\in N$. By Proposition \ref{prop:raag}, $g$ is a word in $\tau_{x_1}^{\pm1},\tau_{x_2}^{\pm1},\dots,\tau_{x_k}^{\pm1}$ for some distinct elements $x_1,x_2,\dots,x_k$ of $X$, and these elements $\tau_{x_j}$ are the standard generators of a right-angled Artin group $A'\subseteq N$. Indeed, setting every generator outside this finite set equal to $1$ gives a retraction onto the group of the induced subgraph. We have $\psi_{2M}(\tau_{x_j})=x_j^{2M}$ for all $1\le j\le k$. Hence, by Theorem \ref{thm:koberda}, the restriction of $\psi_{2M}$ to $A'$ is injective for $M$ sufficiently large, and so $g=1$.
\end{proof}

Gemein \cite[Section 3]{Gemein} classified the local extensions of the Artin representation $B_n\longrightarrow\mathrm{Aut}(\mathbb{F}_n)$ to $\SM$, where $\mathbb{F}_n$ is the free group with generators $x_1,x_2,\dots,x_n$. Here an extension is called local if, for all $1\le i\le n-1$, the image of $\tau_i$ is an endomorphism of $\mathbb{F}_n$ that maps $x_i$ and $x_{i+1}$ into $\langle x_i,x_{i+1}\rangle$ and fixes the other generators. Gemein considered it very likely that local extensions separate any two different singular braids. Lemma~\ref{lem:psi} confirms this.

\begin{consequence}\label{cor:gemein}
Let $n\ge2$ and let $\beta\ne\beta'$ in $\SM$. Then some local extension of the Artin representation to $\SM$ takes different values on $\beta$ and $\beta'$.
\end{consequence}
\begin{proof}
Since $\SM$ embeds in $\SB$ \cite{FKR}, there is $M\ge0$ with $\psi_M(\beta)\ne\psi_M(\beta')$. The composition of $\psi_M$ with the Artin representation maps $\tau_i$, $1\le i\le n-1$, to the $M$-th power of the automorphism given by $\sigma_i$, which preserves $\langle x_i,x_{i+1}\rangle$ and fixes the other generators. So it is a local extension, and it separates $\beta$ and $\beta'$ because the Artin representation is faithful \cite{Artin}.
\end{proof}

\section{The \texorpdfstring{$\Phi$}{Phi}-type extension of the Burau representation \texorpdfstring{$\rho_B$}{rho\_B}}\label{sec:bur}
In this section we prove Theorem \ref{thm:burau}. Let $\Phi_B$ be the $\Phi$-type extension of $\rho_B$ to $\SB$ with parameters $(1-a,0,a)$, that is, for $1\le i\le n-1$,
\[
\Phi_B(\tau_i)=(1-a)\rho_B(\sigma_i)+aI=I_{i-1}\oplus\begin{pmatrix}1-(1-a)t&(1-a)t\\1-a&a\end{pmatrix}\oplus I_{n-i-1}.
\]
An extension of $\rho_B$ is called local, or $2$-local, if the image of each $\tau_i$ has the form $I_{i-1}\oplus M_i\oplus I_{n-i-1}$ with a $2\times 2$ matrix $M_i$, as is the case here; see \cite[Section 2]{Gemein} and \cite{NasserVJM}. The eigenvalues of $\Phi_B(\tau_i)$ are $1$, of multiplicity $n-1$, and $a-(1-a)t$. If $a$ is specialized to an element of a field containing $\QQ(t)$, then $\Phi_B(\tau_i)$ is invertible if and only if $a\ne t/(1+t)$. See also Kozlovskaya and Sokolov \cite[Theorems 5 and 6]{KS} for this condition and for the reduced form of these extensions. The following lemma is closely related to \cite[Proposition 4.3]{Gemein}.

\begin{lemma}\label{lem:burau}
For every integer $M\ge 0$, let
\[
a_M=\frac{(-t)^M+t}{1+t}.
\]
Then $a_M\in\mathbb{Z}[t]$, and $\Phi_B(\tau_i)$ becomes $\rho_B(\sigma_i)^M$ for $a=a_M$ and all $1\le i\le n-1$.
\end{lemma}
\begin{proof}
The polynomial $(-t)^M+t$ vanishes at $t=-1$, so $a_M\in\mathbb{Z}[t]$. Both $(1-a_M)\rho_B(\sigma_i)+a_MI$ and $\rho_B(\sigma_i)^M$ are polynomials in the diagonalizable matrix $\rho_B(\sigma_i)$, so it is enough to compare their eigenvalues. For the eigenvalue $1$ of $\rho_B(\sigma_i)$ both are $1$, and for the eigenvalue $-t$ they are $a_M(1+t)-t=(-t)^M$ and $(-t)^M$.
\end{proof}

We now prove our first main theorem.

\begin{proof}[Proof of Theorem \ref{thm:burau}]
Since $B_n$ is a subgroup of $\SB$ and $\Phi_B$ restricts to $\rho_B$ on $B_n$, $\Phi_B$ is unfaithful whenever $\rho_B$ is unfaithful. It remains to show that $\Phi_B$ is faithful whenever $\rho_B$ is faithful.

Suppose that $\rho_B$ is faithful. Let $g\in\SB$ with $\Phi_B(g)=I$, and let $M\ge 0$. The entries of $\Phi_B(g)$ lie in the ring $R=\mathbb{Z}[t^{\pm1},a,(a-(1-a)t)^{-1}]$. By Lemma \ref{lem:burau}, substituting $a=a_M$ maps $a-(1-a)t$ to the unit $(-t)^M$ of $\mathbb{Z}[t^{\pm1}]$, so it defines a ring homomorphism $R\longrightarrow\mathbb{Z}[t^{\pm1}]$, and it maps $\Phi_B(g)$ to $\rho_B(\psi_M(g))$. Hence $\rho_B(\psi_M(g))=I$, and so $\psi_M(g)=1$. As $M\ge 0$ is arbitrary, Lemma \ref{lem:psi} gives $g=1$. Hence $\Phi_B$ is faithful if and only if $\rho_B$ is faithful, and by Theorem~\ref{thm:burfaith} this holds if and only if $n\le 4$.
\end{proof}

\begin{remark}\label{rem:burau}
For $n=3$, the faithfulness of $\Phi_B$ also follows from the result of Dasbach and Gemein \cite[Theorem 3.3]{DasbachGemein}. Indeed, in each of the matrices $\Phi_B(\sigma_i)$ and $\Phi_B(\tau_i)$, $i=1,2$, the entries of every row add up to $1$, so these matrices fix the vector $(1,1,1)^T$. Hence $\Phi_B$ induces a representation of $SB_3$ of dimension $2$ on the quotient by this vector. Up to equivalence, it is the representation in \cite{DasbachGemein} with $y=1-a$, which is faithful on $SB_3$. If $\Phi_B(g)=I$ for some $g\in SB_3$, then $g$ also acts trivially on the quotient, and so $g=1$.
\end{remark}

\section{The \texorpdfstring{$\Phi$}{Phi}-type extension of the LKB representation \texorpdfstring{$\rho_{LKB}$}{rho\_LKB}}\label{sec:lkb}
In this section we prove Theorem \ref{thm:lkb} and Corollary \ref{cor:linear}. Let $\Phi_{LKB}$ be the $\Phi$-type extension of $\rho_{LKB}$ to $\SB$ with parameters $(a,b,c)$.

\begin{lemma}\label{lem:lkb}
Let $n\ge 2$. For every integer $M\ge 0$ there are $a_M,b_M,c_M\in\mathbb{Q}(q,t)$ such that $\Phi_{LKB}(\tau_i)$ becomes $\rho_{LKB}(\sigma_i)^M$ for $(a,b,c)=(a_M,b_M,c_M)$ and all $1\le i\le n-1$. They are unique if $n\ge 3$.
\end{lemma}
\begin{proof}
We look for $a_M,b_M,c_M\in\mathbb{Q}(q,t)$ such that
\[
a_M\rho_{LKB}(\sigma_i)+b_M\rho_{LKB}(\sigma_i)^{-1}+c_MI=\rho_{LKB}(\sigma_i)^M\ \text{for all } 1\le i\le n-1.
\]
The matrix $\rho_{LKB}(\sigma_i)$ is diagonalizable over $\mathbb{Q}(q,t)$ with eigenvalues in $\{1,-q,tq^2\}$, and both sides are polynomials in $\rho_{LKB}(\sigma_i)$ and $\rho_{LKB}(\sigma_i)^{-1}$. Hence this equality holds if $a_M$, $b_M$ and $c_M$ satisfy the equations
\[
a_M\lambda+b_M\lambda^{-1}+c_M=\lambda^M\ \text{for } \lambda\in\{1,-q,tq^2\}.
\]
For $n\ge 3$ all three eigenvalues occur, and so this condition is also necessary.
These equations form a linear system in $(a_M,b_M,c_M)$, which does not depend on $i$. Its determinant is, up to sign, $(1+q)(1+qt)(1-tq^2)/(tq^2)\ne 0$, so it has a unique solution in $\mathbb{Q}(q,t)$.
\end{proof}

We now prove our second main theorem and deduce the main result of the paper, Corollary~\ref{cor:linear}, that $\SB$ and $\SM$ are linear for all $n\ge 2$.

\begin{proof}[Proof of Theorem \ref{thm:lkb}]
The matrices $\Phi_{LKB}(\tau_i)$, $1\le i\le n-1$, are conjugate to each other, so they have the same determinant $D\in\mathbb{Q}(q,t)[a,b,c]$, and $D\ne 0$ by Remark \ref{rem:phi}. Let $g\in\SB$ with $\Phi_{LKB}(g)=I$, and let $M\ge 0$. The entries of $\Phi_{LKB}(g)$ lie in the ring $R=\mathbb{Q}(q,t)[a,b,c,D^{-1}]$. By Lemma \ref{lem:lkb}, substituting $(a,b,c)=(a_M,b_M,c_M)$ maps $D$ to $\det\rho_{LKB}(\sigma_1)^M\ne 0$, so it defines a ring homomorphism $R\longrightarrow\mathbb{Q}(q,t)$, and it maps $\Phi_{LKB}(g)$ to $\rho_{LKB}(\psi_M(g))$. Hence $\rho_{LKB}(\psi_M(g))=I$, 
and so $\psi_M(g)=1$, since $\rho_{LKB}$ is faithful by Theorem~\ref{thm:lkbfaith}. As $M\ge 0$ is arbitrary, Lemma \ref{lem:psi} gives $g=1$.
\end{proof}

\begin{proof}[Proof of Corollary \ref{cor:linear}]
This follows from Theorem \ref{thm:lkb}.
\end{proof}

\begin{remark}\label{rem:norm}
For $\lambda=1$, the equations in the proof of Lemma~\ref{lem:lkb} give
$a_M+b_M+c_M=1$. The same proof therefore gives faithfulness over
$\mathbb{Q}(q,t,a,b)$ with $c=1-a-b$, where $q$, $t$, $a$ and $b$ are
indeterminates over $\mathbb{Z}$. The case $b=0$, which is the extension in
\cite{BCK}, is not covered by this argument, since one can check that
$b_M\neq0$ for all $M\ge2$.
\end{remark}

\begin{remark}
The proof of Theorem~\ref{thm:lkb} applies to every faithful representation of $B_n$. Let
$\rho$ be such a representation over a field, let $r$ be the
degree of the minimal polynomial of $\rho(\sigma_1)$, and let
$x_0,x_1,\dots,x_{r-1}$ be indeterminates. Polynomials in the matrices $\rho(\sigma_i)$ whose
coefficients do not depend on $i$ satisfy \eqref{eq:s1}--\eqref{eq:s3}, so
$\tau_i\longmapsto\sum_{j=0}^{r-1}x_j\rho(\sigma_i)^j$, $1\le i\le n-1$, defines an
extension of $\rho$ to $\SM$. The matrices $\rho(\sigma_i)$ are conjugate and have the same
minimal polynomial. Hence, for every $M\ge0$, the indeterminates can be specialized so that
the image of $\tau_i$ becomes $\rho(\sigma_i)^M$ for all $1\le i\le n-1$. The case $M=1$ shows that the images of the
$\tau_i$ have nonzero determinants, so we get an extension of $\rho$ to $\SB$ of the same
dimension. It is faithful by the same argument.
\end{remark}


\begin{thebibliography}{99}
\bibitem{Artin} E. Artin, Theorie der Z\"opfe, Abh. Math. Sem. Univ. Hamburg 4 (1925) 47--72.
\bibitem{Baez} J.C. Baez, Link invariants of finite type and perturbation theory, Lett. Math. Phys. 26 (1992) 43--51.
\bibitem{BCK} V.G. Bardakov, N. Chbili, T.A. Kozlovskaya, Extensions of braid group representations to the monoid of singular braids, Mediterr. J. Math. 21 (2024) 180.
\bibitem{BBB} V. Bharathram, J.S. Birman, T.E. Brendle, The Burau representation of the braid group is faithful for $n=4$, preprint, arXiv:2607.05283, 2026.
\bibitem{Bigelow99} S. Bigelow, The Burau representation is not faithful for $n=5$, Geom. Topol. 3 (1999) 397--404.
\bibitem{Bigelow01} S. Bigelow, Braid groups are linear, J. Amer. Math. Soc. 14 (2001) 471--486.
\bibitem{Birman} J.S. Birman, New points of view in knot theory, Bull. Amer. Math. Soc. (N.S.) 28 (1993) 253--287.
\bibitem{Burau} W. Burau, \"Uber Zopfgruppen und gleichsinnig verdrillte Verkettungen, Abh. Math. Sem. Univ. Hamburg 11 (1935) 179--186.
\bibitem{DasbachGemein} O.T. Dasbach, B. Gemein, A faithful representation of the singular braid monoid on three strands, in: C.McA. Gordon, V.F.R. Jones, L.H. Kauffman, S. Lambropoulou, J.H. Przytycki (Eds.), Knots in Hellas '98, Ser. Knots Everything, vol. 24, World Scientific, River Edge, NJ, 2000, pp. 48--58, arXiv:math/9806050.
\bibitem{FM} B. Farb, D. Margalit, A Primer on Mapping Class Groups, Princeton Math. Ser., vol. 49, Princeton University Press, Princeton, 2012.
\bibitem{FKR} R. Fenn, E. Keyman, C. Rourke, The singular braid monoid embeds in a group, J. Knot Theory Ramifications 7 (1998) 881--892.
\bibitem{FRZ} R. Fenn, D. Rolfsen, J. Zhu, Centralisers in the braid group and singular braid monoid, Enseign. Math. (2) 42 (1996) 75--96.
\bibitem{Gemein} B. Gemein, Representations of the singular braid monoid and group invariants of singular knots, Topology Appl. 114 (2001) 117--140.
\bibitem{GP} E. Godelle, L. Paris, On singular Artin monoids, in: J. Burillo, S. Cleary, M. Elder, J. Taback, E. Ventura (Eds.), Geometric Methods in Group Theory, Contemp. Math., vol. 372, Amer. Math. Soc., Providence, RI, 2005, pp. 43--57, arXiv:math/0311346.
\bibitem{Koberda} T. Koberda, Right-angled Artin groups and a generalized isomorphism problem for finitely generated subgroups of mapping class groups, Geom. Funct. Anal. 22 (2012) 1541--1590.
\bibitem{KS} T.A. Kozlovskaya, P.P. Sokolov, Representations of virtual and singular braid groups, Sib. Electron. Math. Rep. 22 (2025) 701--734.
\bibitem{Krammer02} D. Krammer, Braid groups are linear, Ann. of Math. (2) 155 (2002) 131--156.
\bibitem{Lawrence} R.J. Lawrence, Homological representations of the Hecke algebra, Comm. Math. Phys. 135 (1990) 141--191.
\bibitem{LongPaton} D.D. Long, M. Paton, The Burau representation is not faithful for $n\ge 6$, Topology 32 (1993) 439--447.
\bibitem{MagnusPeluso} W. Magnus, A. Peluso, On a theorem of V. I. Arnol'd, Comm. Pure Appl. Math. 22 (1969) 683--692.
\bibitem{Moody} J.A. Moody, The Burau representation of the braid group $B_n$ is unfaithful for large $n$, Bull. Amer. Math. Soc. (N.S.) 25 (1991) 379--384.
\bibitem{NasserVJM} M.N. Nasser, Local extensions and $\Phi$-type extensions of some local representations of the braid group $B_n$ to the singular braid monoid $SM_n$, Vietnam J. Math. 54 (2026) 737--748.
\bibitem{NasserBAG} M.N. Nasser, On the faithfulness of a family of representations of the singular braid monoid $SM_n$, Beitr. Algebra Geom. 67 (2026) 173--182.
\bibitem{Paris} L. Paris, The proof of Birman's conjecture on singular braid monoids, Geom. Topol. 8 (2004) 1281--1300.
\bibitem{Seo} D. Seo, Powers of Dehn twists generating right-angled Artin groups, Algebr. Geom. Topol. 21 (2021) 1511--1533.

\end{thebibliography}
\end{document}